\documentclass[11pt,reqno]{amsart}
\usepackage{amssymb, mathtools, fullpage, color}
\usepackage[colorinlistoftodos]{todonotes}
\usepackage[colorlinks=true, pdfstartview=FitV,linkcolor=blue,citecolor=blue,urlcolor=blue]{hyperref}

\theoremstyle{definition}
\newtheorem {theorem}{Theorem}[section]
\newtheorem {lemma}[theorem]{Lemma}
\newtheorem {corollary}[theorem]{Corollary}
\newtheorem{definition}[theorem]{Definition}

\numberwithin{equation}{section}

\begin{document}

\title[Classification of low degree L-data]{Classification of low degree $L$-data}

\date{\today}

\author[T. Oliver]{Thomas Oliver}
\address{University of Westminster, London, U.K.}
\email{T.Oliver@westminster.ac.uk}

\begin{abstract}
We show that there are no positive $L$-data of degree $1<d<2$.
Here, $L$-data are understood in the sense of Booker, and positivity means that the multiplicity function is negative at only finitely many points.
Together with Booker's results, this completes the classification of positive $L$-data of degree less than two.
The proof adapts the nonlinear twists of Kaczorowski and Perelli to the general archimedean factors arising from Booker's axioms.
As a consequence, for every unitary cuspidal automorphic representation $\pi$ of $\mathrm{GL}_n(\mathbb A_{\mathbb Q})$ and every integer $r$ with $n/2<r<n$, the completed $L$-function $\Lambda(s,\pi)$ has infinitely many zeros whose orders of vanishing are not divisible by $r$.
In particular, every such degree five $L$-function has infinitely many zeros whose orders of vanishing are not divisible by three.
\end{abstract}

\maketitle

\section{Introduction}

$L$-functions are central to contemporary number theory.
Explicit examples may be constructed from arithmetic, and their analytic properties encode deep arithmetic information.
A central classification problem asks when these analytic properties determine their arithmetic origins.
Converse theorems address the recovery of automorphic representations from analytic data, which is an important part of the Langlands programme \cite{Langlands,CPS}.

Selberg~\cite{Selberg} proposed an axiomatic framework for $L$-functions that circumvents their arithmetic construction.
The degree provides an initial constraint on the classification of elements in the Selberg class.
Although the degree is defined analytically, it takes integer values for automorphic $L$-functions.
Kaczorowski and Perelli established the degree one classification \cite{KP1}, excluded the interval $1<d<5/3$ \cite{KP5}, and developed the theory of nonlinear twists \cite{KP6} used to exclude the full interval $1<d<2$ in the extended Selberg class \cite{KP}.
Balasubramanian and Raghunathan~\cite{BR} subsequently explored the same question for a larger axiomatic class allowing quotients of gamma factors.
Booker~\cite{Booker} introduced $L$-data as an alternative axiomatic framework based on Weil's explicit formula, allowing for general archimedean factors and accommodating automorphic $L$-functions without assuming the Ramanujan conjecture.
We adapt the nonlinear twist method of Kaczorowski and Perelli to positive $L$-data, extending Booker's classification from degree less than $5/3$ to all degrees less than $2$ and resolving a problem posed in \cite{Booker}.

Selberg's class provides a setting in which one expects the Generalised Riemann Hypothesis (GRH) to hold.
GRH concerns the location of nontrivial zeros and, more broadly, classification results for $L$-functions can be used to prove theorems about their non-trivial zeros.
GRH is not the end of the story.
For example, it does not assert the vanishing order of the non-trivial zeros. 
For primitive Dirichlet $L$-functions, GRH together with the Grand Simplicity Hypothesis (GSH) implies that all nontrivial zeros are simple \cite{RubinsteinSarnak}.
Related questions about cancellation between distinct $L$-functions have been studied through comparisons of zero multiplicities \cite{BombieriPerelli,Raghunathan1999,Srinivas}.
Neururer--Oliver and Hochfilzer--Oliver proved that certain quotients involving symmetric-square and Artin $L$-functions have infinitely many poles \cite{NeururerOliver,HochfilzerOliver}.
Raghunathan~\cite{Raghunathan2024} establishes a similar result quotients of incomplete cuspidal automorphic $L$-functions whose degrees differ by two.
For $L$-data, the additivity of the explicit formula allows restrictions on degree to obstruct both cancellation in quotients and divisibility of vanishing orders.
Indeed, Booker's classification implies that every completed $L$-function of a unitary cuspidal automorphic representation of $\mathrm{GL}_3$ over $\mathbb Q$ has infinitely many zeros of odd order.
The extension established in this paper shows that every completed $L$-function of a unitary cuspidal automorphic representation of $\mathrm{GL}_5$ over $\mathbb Q$ has infinitely many zeros whose orders are not divisible by three.

We begin by recalling the definition of $L$-datum.
We use the convention $\mathbb N=\{1,2,\ldots\}$ and, for $z\in\mathbb{C}$, we write $\Re z$ and $\Im z$ for its real and imaginary parts.
We recall that a function $\varphi:\mathbb R\to\mathbb C$ is Schwartz if $\varphi\in C^\infty(\mathbb R)$ and $ \sup_{x\in\mathbb R}(1+|x|)^N|\varphi^{(j)}(x)|<\infty$ for all $N,j\in\mathbb Z_{\ge0}$.

\begin{definition}\cite[Definition 1.3]{Booker}
An $L$-datum is a triple of functions
\[
f:\mathbb N\longrightarrow\mathbb C,\qquad
K:(0,\infty)\longrightarrow\mathbb C,\qquad
m:\mathbb C\longrightarrow\mathbb R,
\]
satisfying the following axioms:
\begin{itemize}
\item[(A1)] For every $k>0$, $f(n)(\log n)^k=O_k(1)$ for $n\ge2$, for every $\epsilon>0$,
\[
\sum_{n\le x}|f(n)|^2=O_\epsilon(x^\epsilon),
\]
and $f(1)\in\mathbb R$. 

\item[(A2)] The function $xK(x)$ extends to a Schwartz function on $\mathbb R$, and its limit at $0^+$ is real. 

\item[(A3)] The set $Z=\{z\in\mathbb C:m(z)\ne0\}$ is discrete and lies in a horizontal strip, and, for some $A\ge0$, we have
\[
\sum_{\substack{z\in Z\\|\Re z|\le T}}|m(z)|=O(1+T^A).
\]
Only finitely many $z\in Z$ have $m(z)\notin\mathbb Z$.

\item[(A4)] For every smooth compactly supported $g:\mathbb R\to\mathbb C$ whose Fourier transform
\[
\widehat g(z)=\int_{-\infty}^{\infty}g(x)e^{ixz}\,dx
\]
is real on the real axis, one has
\[
 \sum_{z\in Z}m(z)\widehat g(z)=2\Re\left\{\int_0^\infty K(x)\bigl(g(0)-g(x)\bigr)\,dx-\sum_{n\ge1}f(n)g(\log n)\right\}.
\]
\end{itemize}
The degree of an $L$-datum is
\[
d_F=2\lim_{x\rightarrow0^+}xK(x).
\]
An $L$-datum is called \emph{positive} if the set $\{z\in\mathbb C:m(z)<0\}$ is finite.
\end{definition}

The following theorem completes the classification below degree two initiated in \cite[Theorem~1.7]{Booker}, answering the question posed in \cite[\S1.1]{Booker}. 
It was announced in \cite[Theorem~3.1]{Oliver}, and the present paper provides a detailed proof.

\begin{theorem}\label{thm:gap}
If $F=(f,K,m)$ is a positive $L$-datum, then $d_F\notin(1,2)$.
\end{theorem}

\begin{corollary}\label{cor:zero-orders}
Let $\pi$ be a unitary cuspidal automorphic representation of $\mathrm{GL}_n(\mathbb A_{\mathbb Q})$, where $n\ge3$, and let $\Lambda(s,\pi)$ be its completed $L$-function.
For every integer $r$ satisfying $\frac n2<r<n$, there are infinitely many distinct zeros $\rho$ of $\Lambda(s,\pi)$ such that $r\nmid\operatorname{ord}_{s=\rho}\Lambda(s,\pi)$.
In particular, for $n=5$, there are infinitely many zeros whose orders are not divisible by $3$.
\end{corollary}

\begin{proof}
Let $F_\pi=(f_\pi,K_\pi,m_\pi)$ be the positive $L$-datum of degree $n$ associated with $\pi$, as in \cite[Example~1.4(2)]{Booker}. 
We have $m_\pi(z)=\operatorname{ord}_{s=\frac12+iz}\Lambda(s,\pi)$.
Suppose that all but finitely many zeros of $\Lambda(s,\pi)$ have orders divisible by $r$ and consider $G=\frac1rF_\pi=\left(f_\pi/r,K_\pi/r,m_\pi/r\right)$.
The bounds in axioms~(A1)--(A3) are preserved by this scaling, and the explicit formula in~(A4) is linear.
Moreover, our assumption ensures that $m_\pi(z)/r$ is an integer at all but finitely many points, as required by~(A3).
Consequently, $G$ is a positive $L$-datum with $d_G=n/r\in(1,2)$, contradicting Theorem~\ref{thm:gap}.
\end{proof}

\subsection*{Acknowledgements and AI declaration}
This work started while the author was supported by the Heilbronn Institute for Mathematical Research. 
The author is grateful to the Institute for its generous support over several years, particularly for funding a visit to the Research Institute for Mathematical Sciences (RIMS) at Kyoto University to present preliminary work \cite{Oliver} at the workshop \textsl{Analytic number theory and related areas}.
The author thanks Masatoshi Suzuki for facilitating this visit, Yuichi Kamiya for organising the RIMS workshop, and Andy Booker for many helpful conversations, for inspiring this work, and for his unfailing patience throughout its lengthy development.
ChatGPT-6 Astra Max was used to assist in reviewing and refining the preliminary arguments developed by the author, contributing numerous improvements to their depth and articulation. 
The author takes full responsibility for the exposition and any errors.

\section{Proof of Theorem~\ref{thm:gap}}
Throughout this section, subscripts will be used to indicate the dependence of bounds on constants.
For non-negative functions $f$ and $g$, the notation $f\asymp g$ means that $cg\le f\le Cg$ for some constants $c,C>0$ throughout the specified domain.

Let $F=(f,K,m)$ be an $L$-datum.
For $\Re s>1$, the $L$-function associated to $F$ is defined by
\begin{equation}\label{eq.Lfunction}
L_F(s)
=\exp\left(\sum_{n\ge2}\frac{f(n)}{\log n}\,n^{1/2-s}\right)
=\sum_{n\ge1}a(n)n^{-s}.
\end{equation}
Both series converge absolutely for $\Re s>1$, and we have $a(1)=1$.
If $F$ has degree $d_F>0$, define $\mu_F\in\mathbb C$ by
\[
K(x)=\frac{d_F}{2x}-\frac{\mu_F}{2}+O(x), \qquad(x\to0^+).
\]
For every $t\in\mathbb R$, there is an $L$-datum $F_t=(f_t,K_t,m_t)$ with $L_{F_t}(s)=L_F(s+it)$, $K_t(x)=e^{-itx}K(x)$, $m_t(z)=m(z+t)$, $a_t(n)=a(n)n^{-it}$, and $\mu_{F_t}=\mu_F+id_Ft$.
Consequently, taking $t_*=-\operatorname{Im}\mu_F/d_F$, we obtain $\mu_{F_{t_*}}=\operatorname{Re}\mu_F$ (cf. \cite[Section~3.2]{Booker}).
Henceforth we replace $F$ by $F_{t_*}$ and retain the notation $F$, $L_F$, and $a(n)$ for the translated datum, its associated $L$-function, and its Dirichlet coefficients.
In particular, we assume that $\mu_F\in\mathbb R$.

We use smoothed versions of the nonlinear twists studied by Kaczorowski and Perelli~\cite{KP6,KP}.
For the saddle point techniques underlying their approach, see also \cite[Chapter~II]{Jutila}.
An \emph{additive twist} replaces the coefficients $a(n)$ from equation~\eqref{eq.Lfunction} by $a(n)e(-h(n))$, where $e(u)=\exp(2\pi i u)$ and $h:(0,\infty)\to\mathbb R$ is a smooth function.
We call $h$ the \emph{phase}.
The twist is called \emph{linear} when $h(x)=\alpha x+\beta$ for constants $\alpha,\beta\in\mathbb R$, and \emph{non-linear} otherwise.
In particular, the choice $h(x)=\alpha x^{1/d}$, with $\alpha>0$, corresponds to the \emph{standard twist} of a degree $d$ $L$-function \cite[equation~(1.2)]{KP6}.
For $X>0$ and a smooth function $w\in C_c^\infty((0,\infty))$ of compact support, we define the smoothed non-linear twist:
\[
A_h(X,w)=X^{-1/2}\sum_{n\ge1}a(n)w(n/X)e(-h(n)).
\]
The function $w$ is called the \emph{weight}.
If $\operatorname{supp}(w)\subseteq[a,b]$ with $0<a<b$, only integers satisfying $aX\leq n\leq bX$ contribute to the sum.
For fixed $w$, the summation therefore takes place over an interval of size proportional to $X$.
Motivated by this, we call $X$ the \emph{length}.

A family of weights is \emph{bounded} if their supports lie in a compact subinterval of $(0,\infty)$ and each derivative is uniformly bounded. 
Let $\mathcal W$ be a bounded family of weights. 
Choose $0<\alpha<\beta$ and $M>0$ such that $\operatorname{supp}(w)\subseteq[\alpha,\beta]$ and $\|w\|_\infty\le M$ for every $w\in\mathcal W$.
Since $|e(-h(n))|=1$, we obtain
\begin{equation}\label{eq:trivial}
 \begin{aligned}
|A_h(X,w)|
&\le M X^{-1/2}\sum_{n\le\beta X}|a(n)|\\
&\le M\beta^{1+\epsilon}C_{F,\epsilon}X^{1/2+\epsilon}\\
&\ll_{F,\epsilon,\mathcal W}X^{1/2+\epsilon}, 
\end{aligned}
\end{equation}
where the implied constant is independent of $X$, $h$, and the choice of $w\in\mathcal W$, and $C_{F,\epsilon}:=\sum_{n\ge1}|a(n)|n^{-1-\epsilon}$, which is finite by the absolute convergence of the Dirichlet series for $L_F(s)$ at $s=1+\epsilon$. 

Consider a smooth phase $h:(0,\infty)\to\mathbb R$.
We say that $h$ has \emph{leading term} $b x^\kappa$ if $b,\kappa>0$ and, for some $\delta>0$ and every integer $j\ge0$,
\[
\left(x\frac{d}{dx}\right)^j\bigl(h(x)-b x^\kappa\bigr)=O_j(x^{\kappa-\delta})\qquad (x\to\infty).
\]
Equivalently, for every integer $j\ge0$,
\[
h^{(j)}(x)=b\left(\prod_{\ell=0}^{j-1}(\kappa-\ell)\right)x^{\kappa-j}+O_j(x^{\kappa-\delta-j}),
\]
where the empty product is interpreted as $1$.
This equivalence follows from the identity $x^j(d/dx)^j=D(D-1)\cdots(D-j+1)$, where $D=x\,d/dx$.
In particular, $h'(x)>0$ for sufficiently large $x$, and
\[
xh'(x)=b\kappa x^\kappa+O(x^{\kappa-\delta}),\qquad1+\frac{xh''(x)}{h'(x)}=\kappa+O(x^{-\delta}).
\]
Furthermore, for every compact interval $I\subset\mathbb R$ and every integer $j\ge0$,
\[
\frac{d^j}{dv^j}\left(X^{-\kappa}h(Xe^v)-b e^{\kappa v}\right)=O_{I,j}(X^{-\delta})\qquad (v\in I,\ X\to\infty).
\]
The phases considered in \cite[Theorems~1.2--1.3]{KP} satisfy this definition.
If $h$ has leading term $bx^{\kappa}$, we refer to $\kappa$ as the \textsl{leading exponent} and $b$ as the \textsl{leading coefficient}.

Suppose now that $h$ has leading term $b x^\kappa$ with $d\kappa>1$, and fix $C>0$.
For sufficiently large $r$, let $x_r$ be the large positive stationary point of $x\mapsto C(xr)^{1/d}-h(x)$.
Equivalently, $x_r$ satisfies $\frac{C}{d}r^{1/d}x_r^{1/d-1}=h'(x_r)$, or $ r=R_h(x_r)$ where
\[
R_h(x)=\left(\frac dC\right)^d\frac{(xh'(x))^d}{x}.
\]
For sufficiently large $x$, we have
\[
\frac{xR_h'(x)}{R_h(x)}=d\left(1+\frac{xh''(x)}{h'(x)}\right)-1=d\kappa-1+O(x^{-\delta}).
\]
Hence $R_h$ is eventually strictly increasing and tends to infinity.
Consequently, there is a fixed $x_0>0$ such that, for every sufficiently large $r$, there is a unique stationary point $x_r$ in $[x_0,\infty)$.
Moreover, we have
\[
x_r\sim\left(\frac{C}{db\kappa}\right)^{d/(d\kappa-1)}r^{1/(d\kappa-1)}.
\]
We define the \emph{duality operator} $T_C$ on phases by
\[
(T_C h)(r)=C(x_r r)^{1/d}-h(x_r).
\]
Only its values for sufficiently large $r$ will be used, and elsewhere it may be extended smoothly.
When $C$ is fixed, we write $T=T_C$.
We call $Th$ the \emph{dual phase}.
This operator corresponds, after normalisation, to the operator $T$ of Kaczorowski and Perelli \cite[equation~(1.9)]{KP}.

\begin{lemma}\label{lem:twists}
Let $F$ be a positive $L$-datum of degree $1<d=d_F<2$, normalised so that $\mu=\mu_F\in\mathbb R$.
There is a constant $C>0$ such that the following properties hold as $X\to\infty$:
\begin{enumerate}
\item For the so-called resonant phase $h_0(x)=Cx^{1/d}$ and every fixed nonnegative and nonzero weight $w\in C_c^\infty((0,\infty))$, we have:
\[
|A_{h_0}(X,w)|\asymp_{F,w} X^{1/(2d)}.
\]
\item If the phase $h$ has leading term $b x^\kappa$, with $b>0$ and $d\kappa>1$, then for every fixed $B>0$, we have
\begin{equation}\label{eq:transfer}
A_h(X,w)=\overline{A_{Th}(Y,v_X)}+O_B(X^{-B}),
\end{equation}
where $Y=X^{d\kappa-1}$ and $v_X\in C_c^\infty((0,\infty))$.
Furthermore, for fixed $h$ and $B$, if $w$ varies over a bounded family, then the weights $v_X$ range over a bounded family as $X\to\infty$ and the error term is uniform.
\item If the phase $h$ has leading term $\beta x^{1/d}$, with $\beta>0$, and $(\beta/C)^d\notin\mathbb Z_{\ge1}$, then, for every fixed $B>0$, we have:
\[
A_h(X,w)=O_B(X^{-B}),
\]
uniformly for bounded families of weights.
\end{enumerate}
\end{lemma}

\begin{proof}
We first derive an integral representation common to all three parts.
Throughout this preliminary argument, let $h$ have leading term $b x^\kappa$, with $b>0$ and $\kappa\ge1/d$.
The case $\kappa>1/d$ will be used for  part (2), while the case $\kappa=1/d$ will be used for parts (1) and (3).

Fix a bounded family $\mathcal W\subset C_c^\infty((0,\infty))$ of weights, and let $w\in\mathcal W$.
Choose a compact interval $I_0\subset(0,\infty)$ containing the support of every weight in $\mathcal W$.
We keep all upper bounds and error estimates uniform for $w\in\mathcal W$.
Their implied constants may depend on $F$, $h$, $\mathcal W$, but not on $X$ or on the individual choice of $w$.
The lower bound in part (1) will concern a fixed nonnegative, nonzero weight, as stated.

By \cite[Proposition~2.1]{Booker}, $L_F(s)$ admits a completion $\Lambda_F(s)=\gamma_F(s)L_F(s)$ with meromorphic continuation to a domain $\Omega_F$. 
This domain is obtained from $\mathbb C$ by removing, for each $z$ with $m(z)\notin\mathbb Z$, the horizontal segment $[\tfrac12-|\Im z|,\tfrac12+|\Im z|]+i\Re z$ and the downward vertical ray $\{\tfrac12+it:t\in\mathbb R,\ t\le\Re z\}$. 
On $\Omega_F$, the completion satisfies
\[
\Lambda_F(s)=\overline{\Lambda_F(1-\bar s)}.
\]
Its logarithmic derivative $\Lambda_F'/\Lambda_F$ continues meromorphically to $\mathbb C$, with residue $m(z)$ at $s=\tfrac12+iz$.
The archimedean factor has the expansion
\begin{equation}\label{eq.loggamma}
\log\gamma_F(s)
=(s-\tfrac12)\bigl(\tfrac d2(\log s-1)+c_{-1}\bigr)+\tfrac{\mu}{2}(\log s-1)+\sum_{j=0}^{N-1}c_js^{-j}+O_N(|s|^{-N}),\qquad \Re s\ge\tfrac12,
\end{equation}
where $c_{-1}\in\mathbb R$. 
By \cite[Remark~2.2]{Booker}, the constants in this expansion satisfy $d=2\lim_{x\to0^+}xK(x)$ and $\mu=-2\lim_{x\to0^+}\frac{d}{dx}\bigl(xK(x)\bigr)$.
Define $C=\frac{d}{2\pi}e^{-2c_{-1}/d}$, put $H=X^\kappa$, and introduce
\[
M(s)=\int_0^\infty w(x/X)e(-h(x))x^{s-1}\,dx,
\]
so that Mellin inversion gives
\begin{equation}\label{eq.Mellin}
A_h(X,w)=\frac{X^{-1/2}}{2\pi i}\int_{\Re s=2}L_F(s)M(s)\,ds.
\end{equation}
Choose constants $0<a_1<a_2$ and $\eta>0$, independent of $X$ and of $w\in\mathcal W$, such that $(a_1+\eta)H\le 2\pi xh'(x)\le(a_2-\eta)H$ whenever $x/X\in I_0$, for all sufficiently large $X$.
For $t\notin[a_1H,a_2H]$, the function $t\log x-2\pi h(x)$ has no stationary point on the support of $w(x/X)$. 
Repeated integration by parts therefore gives
\begin{equation}\label{eq.IBP}
M(\sigma+it)\ll_J X^\sigma(H+|t|)^{-J},
\end{equation}
for every $J\ge0$, uniformly for $\sigma$ in a fixed compact interval.

Positivity and (A3) imply that $m(z)\notin\mathbb Z_{\ge0}$ at only finitely many points. 
Choose $t_0>1$ larger than $\Re z$ at every such point. 
By the construction of $\Omega_F$ outlined above, all cuts lie strictly below $\Im s=t_0$, as do all poles of $\Lambda_F$. 
Hence $\Lambda_F$ is holomorphic in a neighbourhood of the closed half-plane $\Im s\ge t_0$, where its functional equation holds.

On the upper half-plane, take $\log s=\log|s|+i\arg s$, with $0<\arg s<\pi$, and define $G_N$ to be the exponential of the main term in equation~\eqref{eq.loggamma}:
\begin{equation}\label{eq.GN}
G_N(s)=\exp\left((s-\tfrac12)\bigl(\tfrac d2(\log s-1)+c_{-1}\bigr)
+\tfrac{\mu}{2}(\log s-1)
+\sum_{j=0}^{N-1}c_js^{-j}\right).
\end{equation}
Since $G_N$ is holomorphic and nonvanishing on the upper half-plane, the quotient $Q_N(s)=\Lambda_F(s)/G_N(s)$ is holomorphic in a neighbourhood of the closed half-strip such that $-1\le\Re s\le2$ and $\Im s\ge t_0$.
On the vertical half-line $s=2+it$ with $t\ge t_0$, equation~\eqref{eq.loggamma} gives
\[
Q_N(2+it)=L_F(2+it)\bigl(1+O_N(t^{-N})\bigr).
\]
By absolute convergence of $L_F$ on $\Re s=2$, and equation~\eqref{eq.IBP}, the part of the integral in equation~\eqref{eq.Mellin} with $t\le t_0$ is $O_B(X^{-B})$.
On $t\in[a_1H,a_2H]$, the bound $M(2+it)\ll X^2$ shows that replacing $L_F$ by $Q_N$ contributes $O_N(X^{3/2}H^{1-N})$.
Outside this interval, the same replacement contributes $O_B(X^{-B})$ by integration by parts.
Consequently, choosing $N$ sufficiently large, we obtain
\[
A_h(X,w)=\frac{X^{-1/2}}{2\pi i}\int_{2+it_0}^{2+i\infty}Q_N(s)M(s)\,ds+O_B(X^{-B}),
\]
where the vertical integral is oriented upwards.
We now move this integral to the vertical half-line $s=-1+it$ with $t\ge t_0$.
To justify this, we first record a growth bound inside the intervening strip.
Put $\Psi(z)=\Lambda_F(\tfrac12+iz)$, let $Z=\operatorname{supp}(m)$, and write $\mathcal E=\{a\in Z:m(a)\notin\mathbb Z_{\ge0}\}$. 
The proof of \cite[Proposition~2.1]{Booker} establishes that, for a sufficiently large integer $p\ge1$, the function
\[
\frac{\Psi'(z)}{\Psi(z)}-q(z),\qquad
q(z)=\frac{m(0)}{z}
+\sum_{a\in Z\setminus\{0\}}\frac{m(a)}{z-a}\left(\frac za\right)^p,
\]
extends to an entire function with at most polynomial growth in every fixed horizontal strip. 
Increasing $p$ only changes $q$ by a polynomial.
We define:
\[
E_p(w)=(1-w)\exp\left(\sum_{\nu=1}^p\frac{w^\nu}{\nu}\right),\qquad P(z)=\prod_{\substack{a\in Z\setminus\mathcal E\\a\ne0}}E_p(z/a)^{m(a)}.
\]
For sufficiently large $p$, axiom (A3) gives $\sum_{a\in Z\setminus\{0\}}|m(a)||a|^{-p-1}<\infty$. 
Since the multiplicities occurring in $P$ are positive integers, this product defines an entire function. 
The bound $\log|E_p(w)|\le C_p|w|^{p+1}$ gives $|P(z)|\le\exp(C(1+|z|)^{p+1})$ for some constant $C>0$. 
Moreover,
\[
\frac{d}{dz}\log E_p(z/a)=\frac{(z/a)^p}{z-a},
\]
so $q-P'/P$ consists of finitely many terms and is polynomially bounded on
\[
\mathcal S=\{z:\Re z\ge t_0,\ |\Im z|\le3/2\}.
\]
The zeros of $\Psi$ and $P$ in $\mathcal S$ coincide with the same multiplicities. 
Thus $\Psi/P$ extends holomorphically without zeros to a neighbourhood of $\mathcal S$, and its logarithmic derivative is polynomially bounded there. 
Integrating this logarithmic derivative along line segments from a fixed base point in $\mathcal S$ gives
\[
|\Psi(z)/P(z)|\le\exp\bigl(C(1+|z|)^{D_0}\bigr)\qquad(z\in\mathcal S),
\]
for some constants $C,D_0>0$. 
Combining this with the bound for $P$, and writing $z=t+i(1/2-\sigma)$, gives the required growth bound for $\Lambda_F(\sigma+it)$. 
Equation~\eqref{eq.GN} gives a bound of the same form for $1/G_N$, so there are constants $D>0$ and $A_N>0$ such that
\[
|Q_N(\sigma+it)|\le\exp\bigl(A_N(1+t)^D\bigr)\qquad(-1\le\sigma\le2,\ t\ge t_0).
\]
On the two vertical boundary lines we have the stronger bounds $Q_N(2+it)\ll_N1$ and $Q_N(-1+it)\ll_N(1+t)^{3d/2}$.
Indeed, the first follows from absolute convergence and the expansion of $\gamma_F$, and the second follows from the functional equation and the same expansion.
Thus $Q_N(s)M(s)$ is absolutely integrable on both vertical half-lines.
Choose an integer $L\ge1$ with $2L>D+1$, and for $\varepsilon>0$ introduce the entire factor $E_\varepsilon(s)=\exp(-\varepsilon(-is)^{2L})$.
Apply Cauchy's theorem to $Q_N(s)M(s)E_\varepsilon(s)$ on the rectangle with vertices $2+it_0$, $2+iR$, $-1+iR$, and $-1+it_0$.
Uniformly for $-1\le\sigma\le2$, we have $\Re(-i(\sigma+iR))^{2L}\ge R^{2L}/2$ for sufficiently large $R$.
For each fixed $\varepsilon>0$, we have $|E_\varepsilon(\sigma+iR)|\le\exp(-\varepsilon R^{2L}/2)$, uniformly for $-1\le\sigma\le2$ and sufficiently large $R$.
Since $2L>D$, this decay outweighs the possible growth $\exp(A_N(1+R)^D)$ of $Q_N$.
For fixed $X$, the function $M(\sigma+iR)$ is bounded uniformly in this range, so the integral over the upper horizontal side tends to zero as $R\to\infty$.
After taking this limit, let $\varepsilon\rightarrow0^+$.
The factors $E_\varepsilon$ are uniformly bounded on the remaining contour for $0<\varepsilon\le1$, so the polynomial bounds on the vertical sides and the rapid decay of $M$ justify dominated convergence.
The lower horizontal side contributes
\[
X^{-1/2}\left|\int_{-1+it_0}^{2+it_0}Q_N(s)M(s)\,ds\right|\ll_J X^{3/2}H^{-J}=O_B(X^{-B})
\]
when $J$ is sufficiently large.
We conclude that
\begin{equation}\label{eq.contour}
A_h(X,w)=\frac{X^{-1/2}}{2\pi i}\int_{-1+it_0}^{-1+i\infty}Q_N(s)M(s)\,ds+O_B(X^{-B}),
\end{equation}
again with the vertical integral oriented upwards.

On the line $s=-1+it$, the functional equation gives
\[
Q_N(-1+it)=\mathcal R_N(t)\sum_{r\ge1}\overline{a(r)}r^{-2+it},\qquad\mathcal R_N(t)=\frac{\overline{\gamma_F(2+it)}}{G_N(-1+it)}.
\]
The Dirichlet series converges absolutely, since $\sum_{r\ge1}|a(r)|r^{-2}<\infty$.
Using $\mu\in\mathbb R$, the expansion in equation~\eqref{eq.loggamma} gives, for every fixed integer $K\ge1$,
\[
\mathcal R_N(t)=t^{3d/2}\exp(-idt(\log t-1)-2ic_{-1}t)\left(\sum_{j=0}^{K-1}b_jt^{-j}+O_{F,N,K}(t^{-K})\right)\qquad(t\to+\infty),
\]
where $b_0\ne0$ and the coefficients $b_j$ depend only on $F$ and $N$.
Thus the error after retaining $K$ terms is $O_{F,N,K}(t^{3d/2-K})$.
Choose a fixed function $\chi\in C_c^\infty((0,\infty))$ such that $0\le\chi\le1$, $\chi=1$ on $[a_1,a_2]$, and $\operatorname{supp}\chi\subset[a_1/2,2a_2]$.
Writing $s=-1+it$ in equation~\eqref{eq.contour} gives
\[
A_h(X,w)=\frac{X^{-1/2}}{2\pi}\int_{t_0}^{\infty}Q_N(-1+it)M(-1+it)\,dt+O_B(X^{-B}).
\]
We insert the factor $\chi(t/H)$ into this integral.
To justify this, recall that $\chi=1$ on $[a_1,a_2]$.
Thus $1-\chi(t/H)\ne0$ only when $t\notin[a_1H,a_2H]$, where equation~\eqref{eq.IBP} gives $M(-1+it)\ll_J X^{-1}(H+t)^{-J}$.
Combining this with $Q_N(-1+it)\ll_N(1+t)^{3d/2}$, we obtain
\[
\begin{aligned}
&X^{-1/2}\int_{t_0}^{\infty}\bigl|(1-\chi(t/H))Q_N(-1+it)M(-1+it)\bigr|\,dt\\
&\qquad\ll_JX^{-3/2}\int_{t_0}^{\infty}(1+t)^{3d/2}(H+t)^{-J}\,dt\\
&\qquad\ll_J X^{-3/2}H^{3d/2+1-J}.
\end{aligned}
\]
Since $H=X^\kappa$, this is $O_B(X^{-B})$ when $J$ is sufficiently large. 
Consequently,
\[
A_h(X,w)=\frac{X^{-1/2}}{2\pi}\int_{t_0}^{\infty}\chi(t/H)Q_N(-1+it)M(-1+it)\,dt+O_B(X^{-B}).
\]
We may now integrate the absolutely convergent Dirichlet series term by term, obtaining
\begin{equation}\label{eq.Ah}
A_h(X,w)=\frac{X^{-1/2}}{2\pi}\sum_{r\ge1}\frac{\overline{a(r)}}{r^2}\int_{t_0}^{\infty}\chi(t/H)\mathcal R_N(t)M(-1+it)r^{it}\,dt+O_B(X^{-B}).
\end{equation}
Since
\[
M(-1+it)=\int_0^\infty w(x/X)e(-h(x))x^{-2+it}\,dx,
\]
equation~\eqref{eq.Ah} becomes
\[
A_h(X,w)=\frac{X^{-1/2}}{2\pi}\sum_{r\ge1}\frac{\overline{a(r)}}{r^2}\int_{t_0}^{\infty}\int_0^\infty\chi(t/H)\mathcal R_N(t)w(x/X)e(-h(x))x^{-2}(xr)^{it}\,dx\,dt\\
+O_B(X^{-B}).
\]
Put $Y=H^d/X$, and for each $r\ge1$ set $y=r/Y$.
In this double integral, make the changes of variables $x=Xe^v$ and $t=Hu$.
Combining $e(-h(x))$, $(xr)^{it}$, and the exponential factor in the expansion of $\mathcal R_N(t)$ gives $\exp(iH\Phi_X(v,u;y))$, where
\[
\Phi_X(v,u;y)=u\left(v+\log y-d(\log u-1)-2c_{-1}\right)-\frac{2\pi h(Xe^v)}{H}.
\]
The subscript records the dependence on $X$, with $H=X^\kappa$.
For fixed $v$ and $y$, the stationary point equation is $\partial\Phi_X/\partial u=v+\log y-d\log u-2c_{-1}=0$.
Its unique positive solution is $u_0=e^{-2c_{-1}/d}(ye^v)^{1/d}$.
Substituting $u=u_0$ into $H\Phi_X(v,u;y)$ and using $x=Xe^v$, $r=Yy$, and $XY=H^d$ gives
\begin{equation}\label{eq.Hphi}
H\Phi_X(v,u_0;y)=dHu_0-2\pi h(Xe^v)=2\pi\bigl(C(xr)^{1/d}-h(x)\bigr).
\end{equation}
Fix $B>0$ and truncate the expansion of $\mathcal R_N(t)$ after $K$ terms. 
Since $t\asymp H$ on the support of $\chi(t/H)$, the omitted terms contribute $O(X^{-3/2}H^{3d/2+1-K})$ to $A_h(X,w)$.
We choose $K$ sufficiently large that this is $O_B(X^{-B})$.
Define
\[
U_X(v,u)=\chi(u)w(e^v)e^{-v}u^{3d/2}\sum_{j=0}^{K-1}b_jH^{-j}u^{-j}.
\]
The functions $U_X$ have support in a fixed compact subset of $\mathbb R\times(0,\infty)$, and every derivative with respect to $v$ and $u$ is bounded independently of $X$.
These bounds are uniform when $w$ ranges over a bounded family of weights.
After the changes of variables $x=Xe^v$ and $t=Hu$, we have
\[
A_h(X,w)=\sum_{r\ge1}\overline{a(r)}\,\mathcal K_X(r)+O_B(X^{-B}),
\]
where, writing $y=r/Y$, we define
\[
\mathcal K_X(r)=\frac{HY^{-1/2}y^{-2}}{2\pi}\int_{-\infty}^{\infty}\int_0^\infty U_X(v,u)\exp(iH\Phi_X(v,u;y))\,du\,dv.
\]
The factor outside this integral follows from $dt=H\,du$, $x^{-2}\,dx=X^{-1}e^{-v}\,dv$,
and the factor $H^{3d/2}$ in the expansion of $\mathcal R_N(Hu)$. 
Indeed, $X^{-3/2}H^{3d/2+1}r^{-2}=HY^{-1/2}y^{-2}$.
Choose $M_0>0$ such that $|v-d\log u-2c_{-1}|\le M_0$ on a fixed compact set containing the supports of all the functions $U_X$, and put
\[
I=[e^{-M_0-2},e^{M_0+2}].
\]
Since $\partial_u\Phi_X(v,u;y)=\log y+v-d\log u-2c_{-1}$, we have $|\partial_u\Phi_X(v,u;y)|\ge1$ on the support of $U_X$ whenever $y\notin I$.
Moreover, if $\partial_u\Phi_X(v,u;y)=0$ at a point of this support, then $y\in[e^{-M_0},e^{M_0}]$, a compact subinterval of the interior of $I$.
These statements hold uniformly in $X$ and in $w\in\mathcal W$.

\textsl{Proof of (2):} 
Suppose that $d\kappa>1$. 
For $y=r/Y\in I$, let $x_r$ be the unique large stationary point defining $Th(r)$. 
The estimates for $R_h$ established above give $x_r\asymp r^{1/(d\kappa-1)}\asymp X$, uniformly for $y\in I$. 
Put $v_r=\log(x_r/X)$ and $u_r=2\pi x_rh'(x_r)/H$. 
The defining equation $r=R_h(x_r)$ gives
\[
\partial_v\Phi_X(v_r,u_r;y)=\partial_u\Phi_X(v_r,u_r;y)=0,\qquad H\Phi_X(v_r,u_r;y)=2\pi Th(r).
\]
The matrix of second derivatives with respect to $v$ and $u$ is
\[
D^2_{v,u}\Phi_X=
\begin{pmatrix}
-\dfrac{2\pi}{H}\bigl(xh'(x)+x^2h''(x)\bigr)&1\\
1&-\dfrac{d}{u}
\end{pmatrix}.
\]
At $(v_r,u_r)$, its determinant is
\[
\det D^2_{v,u}\Phi_X(v_r,u_r;y)=d\left(1+\frac{x_rh''(x_r)}{h'(x_r)}\right)-1=d\kappa-1+o(1),
\]
uniformly for $y\in I$.
Since $d\kappa>1$, this determinant is bounded away from zero for sufficiently large $X$.
The leading term hypothesis gives $H^{-1}h(Xe^v)\to b e^{\kappa v}$ in every $C^j$ norm on compact $v$-intervals. 
Consequently, $\Phi_X$ and all its derivatives converge uniformly on compact subsets of $\mathbb R\times(0,\infty)\times I$ to
\[
\Phi_\infty(v,u;y)=u\left(v+\log y-d(\log u-1)-2c_{-1}\right)-2\pi b e^{\kappa v}.
\]
For each $y\in I$, this limiting phase has a unique critical point, depending smoothly on $y$, with Hessian determinant $d\kappa-1$. 
These critical points lie in a fixed compact subset of $\mathbb R\times(0,\infty)$. 
The uniform implicit function theorem therefore gives the corresponding critical points of $\Phi_X$, with uniformly bounded derivatives in $y$, for all sufficiently large $X$.

On the common compact support of the weights $U_X$, outside fixed small neighbourhoods of these critical points, the norm of the gradient of $\Phi_X$ is bounded below by a positive constant uniformly in $X$ and $y$. 
Repeated integration by parts applies there. Inside these neighbourhoods the Hessians are uniformly nondegenerate, and the phase and weight derivatives are uniformly bounded. 
The neighbourhoods are chosen independently of the support of any individual weight, so the argument also applies when a critical point crosses the boundary of that support. 
Applying \cite[Theorem~7.7.5]{Hormander} in these neighbourhoods, together with integration by parts elsewhere, gives
\[
\int_{-\infty}^{\infty}\int_0^\infty U_X(v,u)\exp(iH\Phi_X(v,u;y))\,du\,dv
=\frac{e(Th(Yy))}{H}\sum_{j=0}^{J-1}H^{-j}q_{j,X}(y)+O_J(H^{-J-1}),
\]
for every fixed integer $J\ge1$, uniformly for $y\in I$.
Here the factor $H^{-1}$ is the leading power in the stationary phase expansion for two integration variables.
Each coefficient $q_{j,X}(y)$ is determined by derivatives of $U_X$ and $\Phi_X$ at $(v_r,u_r)$, together with the
inverse of the matrix $D^2_{v,u}\Phi_X(v_r,u_r;y)$.
The derivative bounds and the lower bound for its determinant
give uniform bounds for every derivative of $q_{j,X}$
with respect to $y$.
The coefficients vanish when the critical point lies outside
the support of $U_X$.
By our choice of $I$, they are supported in
$[e^{-M_0},e^{M_0}]$, which lies in the interior of $I$.
They therefore extend by zero to smooth functions on
$(0,\infty)$.
Put
\[
 W_{X,J}(y)
 =\frac{y^{-2}}{2\pi}
   \sum_{j=0}^{J-1}H^{-j}q_{j,X}(y).
\]
For fixed $J$, these functions form a bounded family of
weights. Multiplying the preceding expansion by
$HY^{-1/2}y^{-2}/(2\pi)$ gives
\[
 \mathcal K_X(r)
 =Y^{-1/2}e(Th(r))W_{X,J}(r/Y)
  +O_J(Y^{-1/2}H^{-J})
 \qquad(r/Y\in I).
\]
Absolute convergence of $L_F(s)$ for $\Re s>1$ gives
$\sum_{r/Y\in I}|a(r)|\ll_\epsilon Y^{1+\epsilon}$.
Hence the total contribution of these remainders is
\[
 \sum_{r/Y\in I}|a(r)|\,O_J(Y^{-1/2}H^{-J})
 =O_{J,\epsilon}(Y^{1/2+\epsilon}H^{-J}).
\]
It remains to estimate $\mathcal K_X(r)$ when $r/Y\notin I$.
By the choice of $I$, we have
$|\partial_u\Phi_X(v,u;r/Y)|\ge1$
on the support of $U_X$ whenever $r/Y\notin I$.
Integrating by parts $J$ times in $u$ gives
\[
 |\mathcal K_X(r)|
 \ll_J H^{1-J}Y^{-1/2}(r/Y)^{-2}.
\]
Consequently,
\[
 \sum_{r/Y\notin I}|a(r)\mathcal K_X(r)|
 \ll_J H^{1-J}Y^{3/2}
        \sum_{r\ge1}\frac{|a(r)|}{r^2}
 \ll_{F,J}H^{1-J}Y^{3/2}.
\]
Since $H=X^\kappa$ and $Y=X^{d\kappa-1}$, choosing
$J$ sufficiently large makes both summed error terms
$O_B(X^{-B})$. We obtain
\[
 A_h(X,w)
 =Y^{-1/2}\sum_{r\ge1}
   \overline{a(r)}\,W_{X,J}(r/Y)e(Th(r))
   +O_B(X^{-B}).
\]
Define $v_X(y)=\overline{W_{X,J}(y)}$.
The sum on the right is then
$\overline{A_{Th}(Y,v_X)}$, which proves part (2).

We now prove parts (1) and (3), for which $\kappa=1/d$.
Thus $H=X^{1/d}$ and $Y=1$.
We use the common integral representation above with these values,
choosing the truncation orders sufficiently large for the errors
below.
Since $d\kappa-1=0$, the nondegeneracy argument used in part (2)
for stationary phase in two variables is no longer available.
However, $\partial_u^2\Phi_X(v,u;r)=-d/u$ remains bounded away
from zero on the support of the integration weight.
We therefore apply stationary phase in $u$ alone and then examine
the resulting integral in $v$ separately for parts (1) and (3).
Here $Y=1$, so $y=r$.
By the choice of $I$, the same integration-by-parts
estimate gives
\[
 \sum_{r\notin I}|a(r)\mathcal K_X(r)|
 \ll_J H^{1-J}\sum_{r\ge1}\frac{|a(r)|}{r^2}.
\]
Taking $J$ sufficiently large makes this $O_B(X^{-B})$.
It therefore remains to consider the finitely many integers
$r\in I$.
For each of these integers $r$, use the stationary point
$u_0(v,r)$ defined above, with $y=r$.
Defining
\[
 \Theta_{r,X}(v)
 =H\Phi_X(v,u_0(v,r);r)
 =2\pi\bigl(C(rXe^v)^{1/d}-h(Xe^v)\bigr),
\]
the one-dimensional stationary phase theorem gives
\[
\int_0^\infty U_X(v,u)e^{iH\Phi_X(v,u;r)}\,du
=H^{-1/2}e^{i\Theta_{r,X}(v)}\left(\sum_{j=0}^{J-1}H^{-j}P_{j,X}(v,r)+O_J(H^{-J})\right),
\]
where
\[
P_{0,X}(v,r)=e^{-i\pi/4}\left(\frac{2\pi u_0(v,r)}{d}\right)^{1/2}U_X(v,u_0(v,r)).
\]
The functions $P_{j,X}(\,\cdot\,,r)$ have support in the fixed compact support of $w(e^v)$, and all their derivatives with respect to $v$ are bounded uniformly in $X$.
The expansion holds uniformly on this compact set and can be taken to any fixed order.

\textsl{Proof of (1):}
First suppose that $h=h_0$, where $h_0(x)=Cx^{1/d}$.
Then
\[
\Theta_{r,X}(v)=2\pi C(r^{1/d}-1)He^{v/d}.
\]
For each of the finitely many integers $r\ne1$ under consideration, $\Theta'_{r,X}(v)=(2\pi C/d)(r^{1/d}-1)He^{v/d}$ has absolute value bounded below by a positive constant times $H$ on the support of $w(e^v)$.
Repeated integration by parts in $v$, applied to the terms of the expansion above, therefore gives $O_B(X^{-B})$. 
The remainder has the same bound when the expansion is taken to sufficiently many terms.
For $r=1$, we have $\Theta_{1,X}(v)=0$ for every $v$.
Moreover, the choice of $\chi$ ensures that $\chi(u_0(v,1))=1$ on the support of $w(e^v)$.
Consequently,
\[
U_X(v,u_0(v,1))=b_0w(e^v)e^{-v}u_0(v,1)^{3d/2}+O_w(H^{-1}).
\]
Using $a(1)=1$ and the factor $H/(2\pi)$ in $\mathcal K_X(1)$, we obtain
\[
A_{h_0}(X,w)=\frac{b_0e^{-i\pi/4}}{\sqrt{2\pi d}}\,H^{1/2}\int_{-\infty}^{\infty}w(e^v)e^{-v}u_0(v,1)^{3d/2+1/2}\,dv+O_w(H^{-1/2}).
\]
Substituting $u_0(v,1)=e^{-2c_{-1}/d}e^{v/d}$ and then setting $z=e^v$ gives
\[
A_{h_0}(X,w)=c_F X^{1/(2d)}\int_0^\infty w(z)z^{-1/2+1/(2d)}\,dz+O_w(X^{-1/(2d)}),
\]
where $c_F\ne0$ depends only on $F$.
The integral is strictly positive when $w$ is nonnegative and nonzero, proving part (1).

\textsl{Proof of (3):}
We may apply the same argument to a function $h$ with leading term $\beta x^{1/d}$, where $\beta>0$.
Writing $x=Xe^v$, the leading term assumption gives
\[
\Theta'_{r,X}(v)=\frac{2\pi}{d}(Cr^{1/d}-\beta)x^{1/d}+O(HX^{-\delta}).
\]
If $(\beta/C)^d\notin\mathbb Z_{\ge1}$, then $Cr^{1/d}-\beta\ne0$ for every positive integer $r$.
For the finitely many integers $r\in I$, it follows that $|\Theta'_{r,X}(v)|\gg H$ on the support of $w(e^v)$, uniformly for sufficiently large $X$.
Repeated integration by parts in $v$, together with the estimate for $r\notin I$, now gives
$A_h(X,w)=O_B(X^{-B})$ for every fixed $B>0$.
\end{proof}

We note some properties of the duality operator $T$ relevant to the proof of Theorem~\ref{thm:gap}.
If $h$ has leading term $b x^\kappa$, with $b>0$ and $d\kappa>1$, then $T^2h=h$ for sufficiently large arguments, and $Th$ has leading exponent $\kappa/(d\kappa-1)$.
In addition to the duality operator $T$, we introduce the shift operators:
\[
S^\ell h(x)=h(x)+\ell x\qquad(\ell\in\mathbb Z).
\]
We will use the notation $S=S^1$.
Note that $A_{S^{\ell}h}(X,w)=A_h(X,w)$.

The following lemma adapts the construction of Kaczorowski and Perelli~\cite[Theorem~1.3 and Section~4]{KP}.
Their duality operator agrees with $T_C$ upon setting $q=(2\pi C)^{-d}$ in their notation.
We use shifts $S^{-m_j}$ with $m_j>0$ and verify explicitly that every application of $T$ involves a phase with positive leading coefficient.
We also keep track of the remainder estimates required by Lemma~\ref{lem:twists}.
Finally, the product identity corresponding to \cite[Lemma~4.4]{KP} ensures that successive applications of equation~\eqref{eq:transfer} return the length of the smoothed twist to its original value.

\begin{lemma}\label{lem:phase-composition}
Let $1<d<2$, $C>0$, $T=T_C$, and $h_0(x)=Cx^{1/d}$.
Define $e_0=1$, and for $j>0$, define $e_j$ by the recursion $e_{j}=de_{j-1}-1$.
Denote by $k\ge0$ the unique integer such that $e_k\ge1/d>e_{k+1}$.
Set $L_0=S$. 
If $k=0$, then $L_0h_0$ has leading term $x$ and $A_{L_0h_0}(X,w)=A_{h_0}(X,w)$.
If $k\ge1$, there exist positive integers $m_1,\ldots,m_{k-1}$ and $M$ (independent of $X$) such that, for every integer $m\ge M$, the compositions
\[
L_{j+1}=L_j^{-1}T S^{-m_{j+1}}T L_j\quad(0\le j<k),
\]
with $m_k=m$, satisfy:

\begin{enumerate}
\item Every intermediate phase obtained when applying the factors of $L_{j+1}$ to $h_0$ has a leading term.
Furthermore, every phase to which $T$ is applied has positive leading coefficient and leading exponent strictly greater than $1/d$.
In particular, every application of $T$ is well defined for sufficiently large arguments.

\item The terminal phase $g_m=L_kh_0$ has leading term $\beta_m x^{e_k}$, where $\beta_m=A+Bm>0$ and $A\in\mathbb R$ and $B>0$ depend only on $d$, $C$, and the fixed integers $m_1,\ldots,m_{k-1}$, and are independent of $m$.

\item If $\kappa_1,\ldots,\kappa_N$ are the leading exponents of the phases immediately before the successive applications of $T$ in the expanded composition $L_k$, then $N$ is even and
\[
\prod_{\nu=1}^{N}(d\kappa_\nu-1)=1.
\]
In particular, if the length is initially $X$, every intermediate length is a fixed positive power of $X$.
More precisely, each application of $T$ raises the current length to the power $d\kappa_\nu-1$, each application of $S$ leaves it unchanged, and the final length is $X$.
\end{enumerate}
\end{lemma}

\begin{proof}
The case $k=0$ is immediate, since $L_0h_0(x)=x+Cx^{1/d}$ and $S$ leaves the length unchanged. 
Henceforth, we suppose that $k\ge1$.
All identities between phases are understood for sufficiently large positive arguments. 
All integers are fixed before $X$ tends to infinity, and the asymptotic constants may depend on these fixed choices. 
Write $D=x\,d/dx$, and use the notation $R(x)=O_\infty(x^\alpha)$ to mean that $D^jR(x)=O_j(x^\alpha)$ for every integer $j\ge0$. 
When the independent variable is $r$ or $z$, we use the corresponding logarithmic derivative. 
Thus the hypothesis that $h$ has leading term $b x^\kappa$ means that $h(x)=b x^\kappa+O_\infty(x^{\kappa-\delta})$ for some $\delta>0$.

We first establish two estimates for the composition $P_t=TS^tT$. 
For these auxiliary calculations only, we allow $t$ to be real, with $S^t h(x)=h(x)+tx$. 
Only integer values of $t$ will occur in the compositions $L_j$. 
Suppose that
\[
h(x)=b x^\kappa+O_\infty(x^{\kappa-\delta}), \qquad b>0,\qquad \frac1d<\kappa\le1,
\]
and put $p=d\kappa-1$, $\rho=\kappa-p=1-(d-1)\kappa$, and $c(h)=(db\kappa/C)^d$. 
Both $p$ and $\rho$ are positive.

Let $z_h(r)$ denote the stationary point defining $Th(r)$. 
Thus $r=R_h(z_h(r))$, where $R_h$ is the function defined above.
The leading term estimates for $h$ give
\[
R_h(z)=c(h)z^p\bigl(1+O_\infty(z^{-\delta})\bigr), \qquad \frac{zR_h'(z)}{R_h(z)}=p+O_\infty(z^{-\delta}).
\]
Consequently, $R_h$ is strictly increasing for sufficiently large $z$, and inversion followed by repeated differentiation gives
\[
z_h(r)=c(h)^{-1/p}r^{1/p}\bigl(1+O_\infty(r^{-\delta/p})\bigr).
\]
At the stationary point, we have
\[
Th(r)=d\,z_h(r)h'(z_h(r))-h(z_h(r)).
\]
It follows that $Th$ has a positive leading coefficient and leading exponent $\kappa^*=\kappa/p>1$, with a remainder satisfying the differentiated estimates. 
Thus $Th(r)+tr$ has the same leading term as $Th(r)$ for every fixed real $t$, and both applications of $T$ in $P_t$ are well defined.
Differentiating the critical value defining $Th$ gives
\[
(Th)'(r)=\frac Cd\,z_h(r)^{1/d}r^{1/d-1}.
\]
This identity also verifies $T^2h=h$. 
Indeed, if $r=R_h(x)$, then $z_h(r)=x$, so $r$ is the stationary point defining $T(Th)(x)$. 
Substituting $Th(r)=C(xr)^{1/d}-h(x)$ into the definition of $T(Th)(x)$ gives $T(Th)(x)=h(x)$.

Let $r_t(x)$ be the stationary point defining $P_t h(x)$, and put $z_t(x)=z_h(r_t(x))$. The two stationary point equations give
\[
r_t(x)=R_h(z_t(x)),\qquad x^{1/d}-z_t(x)^{1/d}=\frac{dt}{C}\,r_t(x)^{1-1/d}.
\]
Eliminating $r_t(x)$ yields
\[
x=z_t(x)\left(1+t\left(\frac dC\right)^d\frac{(z_t(x)h'(z_t(x)))^{d-1}}{z_t(x)}\right)^d.
\]
Regarding the right-hand side as a function of $z=z_t(x)$, the term added to $1$ is $O_\infty(z^{-\rho})$. 
The right-hand side is therefore $z+O_\infty(z^{1-\rho})$, with derivative $1+O(z^{-\rho})$. 
Inverting this relation and repeatedly differentiating it gives
\[
z_t(x)=x+O_\infty(x^{1-\rho}),\qquad r_t(x)=c(h)x^p+O_\infty(x^{p-\eta}),\qquad\eta=\min(\delta,\rho)>0.
\]
These estimates are uniform when $t$ ranges over a fixed compact interval.
Since
\[
P_t h(x)=C(xr_t(x))^{1/d}-Th(r_t(x))-t r_t(x),
\]
differentiation with respect to $t$ gives
\[
\frac{\partial}{\partial t}P_t h(x)=-r_t(x),
\]
because the terms involving $\partial r_t/\partial t$ cancel by the stationary point equation. 
Integrating from $0$ to a fixed real number $n$, and using $P_0h=h$, proves
\begin{equation}\label{eq:phase-block-change}
P_nh(x)=h(x)-n c(h)x^{d\kappa-1}+O_\infty(x^{d\kappa-1-\eta}).
\end{equation}
This is the first of the two estimates. 
Since $d\kappa-1<\kappa$, it also shows that $P_nh$ retains the positive leading term $b x^\kappa$.

We next show that, for two phases with the same leading term, applying $P_n$ to both leaves the leading term of their difference unchanged. 
Suppose that, for some real $a\ne0$,
\[
g(x)-h(x)=a x^\lambda+O_\infty(x^{\lambda-\varepsilon}),
\qquad 0<\lambda<\kappa,\qquad \varepsilon>0.
\]
Write $v=g-h$ and $h_\theta=h+\theta v$ for $0\le\theta\le1$. 
The phases $h_\theta$ satisfy $h_\theta(x)=b x^\kappa+O_\infty(x^{\kappa-\delta_0})$, uniformly in $\theta$, where $\delta_0=\min(\delta,\kappa-\lambda)>0$. 
They therefore have the same positive leading term, and the preceding construction applies uniformly in $\theta$.

Let $z_{\theta,n}(x)$ denote the function $z_n(x)$ obtained by replacing $h$ with $h_\theta$ in the preceding construction. 
Differentiating the two critical values with respect to $\theta$ gives
\[
\frac{\partial}{\partial\theta}P_n h_\theta(x)=v(z_{\theta,n}(x)).
\]
Indeed, for fixed $r$, differentiating $Th_\theta(r)$ gives $-v(z_{h_\theta}(r))$, and the outer application of $T$ introduces a second minus sign. 
In both differentiations, the terms involving derivatives of the stationary points vanish by their defining equations.
The preceding estimates give $z_{\theta,n}(x)=x+O_\infty(x^{1-\rho})$, uniformly in $\theta$. 
It follows that
\[
v(z_{\theta,n}(x))=a x^\lambda+O_\infty(x^{\lambda-\varepsilon'}),
\qquad \varepsilon'=\min(\varepsilon,\rho)>0.
\]
Integration over $0\le\theta\le1$ therefore proves
\begin{equation}\label{eq:phase-block-perturbation}
P_ng(x)-P_nh(x)=a x^\lambda+O_\infty(x^{\lambda-\varepsilon'}).
\end{equation}
This is the second estimate. 

We now construct the compositions $L_j$. 
Since $P_n^{-1}=P_{-n}$, every $L_j$ and its inverse can be written as a finite composition of operators $P_n$ and $S^{\pm1}$. 
In the recursively expanded expression for $L_j$, the first operation applied is always $S$.

\textsl{Proof of part (1):}
Put $g_j=L_jh_0$.
We prove by induction that $g_j$ has positive leading term $b_jx^{e_j}$.
We also maintain the following properties when $L_j$ is viewed as a composition of $P_n$ and $S^{\pm1}$.
Every phase obtained after the initial $S$ has positive leading coefficient and leading exponent in $[e_j,1]$, and every phase to which $P_n$ is applied has leading exponent greater than $1/d$.

For $j=0$, these assertions follow from
\[
g_0(x)=x+Cx^{1/d},\qquad b_0=1.
\]
Suppose that they hold for some $j<k$.
Then
\[
\frac1d\le e_{j+1}<e_j\le1,\qquad e_j>\frac1d.
\]
Choose a positive integer $m_{j+1}$.
Applying \eqref{eq:phase-block-change} to $g_j$ gives
\[
P_{-m_{j+1}}g_j(x)=g_j(x)+m_{j+1}c(g_j)x^{e_{j+1}}+O_\infty(x^{e_{j+1}-\eta})
\]
for some $\eta>0$, where
\[
c(g_j)=\left(\frac{d b_j e_j}{C}\right)^d>0.
\]
Apply $L_j^{-1}$ to this phase, comparing the successive phases with those obtained by applying $L_j^{-1}$ to $g_j$.
The latter computation retraces the phases in $L_jh_0$ and ends at $h_0$.
Apart from this final phase, all its phases have positive leading coefficients and leading exponents in $[e_j,1]$.

Since $e_{j+1}<e_j$, we may apply \eqref{eq:phase-block-perturbation} at each occurrence of
$P_n$ in the inverse composition.
At each shift, the difference is preserved exactly.
Induction along this finite composition shows that the difference retains leading term
$m_{j+1}c(g_j)x^{e_{j+1}}$, with a differentiated remainder of strictly smaller order.
At each stage before the final step, the two phases have the same leading term. 

The final operation in $L_j^{-1}$ is $S^{-1}$.
Consequently,
\begin{equation}\label{eq:phase-composition-induction}
g_{j+1}(x)=h_0(x)+m_{j+1}c(g_j)x^{e_{j+1}}+O_\infty(x^{e_{j+1}-\eta_j})
\end{equation}
for some $\eta_j>0$.
Because $e_{j+1}\ge1/d$, the resulting leading coefficient is
\[
b_{j+1}
=
\begin{cases}
m_{j+1}c(g_j),&e_{j+1}>1/d,\\
C+m_{j+1}c(g_j),&e_{j+1}=1/d.
\end{cases}
\]
Thus $g_{j+1}(x)=b_{j+1}x^{e_{j+1}}+O_\infty(x^{e_{j+1}-\delta_{j+1}})$, where $\delta_{j+1}=\min(\eta_j,e_{j+1}-1/d)>0$ if $e_{j+1}>1/d$, and $\delta_{j+1}=\eta_j$ if $e_{j+1}=1/d$.
In the composition $L_{j+1}=L_j^{-1}P_{-m_{j+1}}L_j$, viewed in terms of $P_n$ and $S^{\pm1}$, every phase after the initial $S$ and before the final $S^{-1}$ has positive leading coefficient and leading exponent in $[e_j,1]$. 
The final phase has positive leading coefficient and leading exponent $e_{j+1}$. 
Thus all phases after the initial $S$ have leading exponents in $[e_{j+1},1]$, and every phase to which $P_n$ is applied has leading exponent at least $e_j>1/d$. This completes the induction.

The intermediate phases inside each $P_n=TS^nT$ also satisfy the required conditions.
Indeed, if its input has leading exponent $\kappa$, then the two inputs to $T$ have leading exponents $\kappa>1/d$ and $\kappa^*>1$, respectively, and positive leading coefficients.
The estimates above apply throughout.
This concludes the proof of part (1).

\textsl{Proof of part (2):}
Fix any positive integer values of $m_1,\ldots,m_{k-1}$ and put $m_k=m$.
Taking $j=k-1$ in \eqref{eq:phase-composition-induction} shows that the leading coefficient of $g_k$ is
\[
\beta_m=A+Bm,\qquad B=c(g_{k-1})>0,\qquad
A=
\begin{cases}
0,&e_k>1/d,\\
C,&e_k=1/d.
\end{cases}
\]
Since $g_{k-1}$ depends only on $d$, $C$, and the fixed integers $m_1,\ldots,m_{k-1}$, the coefficient $B$ is independent of $m$.
Thus every positive integer $m$ is admissible, and we may take $M=1$.
This concludes the proof of part (2).

\textsl{Proof of part (3):}
Consider one occurrence of $P_n$ whose input has leading exponent $\kappa$. By part (1), we have $1/d<\kappa\le1$.
Its first application of $T$ changes that exponent to $\kappa^*=\kappa/(d\kappa-1)>1$.
The intervening linear shift leaves $\kappa^*$ unchanged.
The two factors governing the changes of length therefore satisfy
\[
(d\kappa-1)(d\kappa^*-1)=1.
\]
Hence each complete occurrence of $P_n$ returns the length to its previous value.
The operators $S^{\pm1}$ leave the length unchanged, so the product of all the factors in $L_k$ is one.
Every factor is positive, and therefore every intermediate length is a fixed positive power of $X$.
Each $P_n$ contains two occurrences of $T$, so their total number is even.
This concludes the proof of part (3).
\end{proof}

\begin{proof}[Proof of Theorem~\ref{thm:gap}]
The final argument mimics that of Kaczorowski and Perelli~\cite[pp.~1404--1406]{KP}, reformulated here in terms of smoothed twists and their lengths.
In particular, we apply integer shifts and duality to the resonant twist $A_{h_0}(X,w)$, preserving its magnitude up to errors tending to zero. 
The transformations produce either a twist at a smaller length or a nonresonant phase, allowing the trivial bound or Lemma~\ref{lem:twists}(3) to contradict the initial lower bound.

Suppose that $F$ is a positive $L$-datum with $1<d_F=d<2$.
Fix a nonnegative, nonzero weight $w$.
Part (1) of Lemma~\ref{lem:twists} gives a smoothed twist $A_{h_0}(X,w)$ of magnitude $\asymp X^{1/(2d)}$.
Let $(e_j)$, $k$, and $L_k$ be as above.
The phase $L_kh_0$ has leading exponent $e_k$.
For each fixed choice of the integer shifts, we apply equation~\eqref{eq:transfer} at each occurrence of $T$ and use invariance under integer shifts. 
We apply the uniform bounded-family assertion in part (2) of Lemma~\ref{lem:twists} inductively: starting from the bounded family $\{w\}$, each application produces another bounded family of weights, to which the next application of equation~\eqref{eq:transfer} applies uniformly. 
Every intermediate length is a fixed positive power of $X$, so the finitely many error terms sum to $o(1)$. 
Since $L_k$ contains an even number of occurrences of $T$, the conjugations cancel, giving
\[
A_{h_0}(X,w)=A_{L_kh_0}(X,W_X)+o(1),
\]
where $W_X$ ranges over a bounded family as $X\to\infty$.

If $e_k>1/d$, apply equation~\eqref{eq:transfer} once more. 
Part (2) of Lemma~\ref{lem:twists} again ensures that the resulting weights form a bounded family.
The resulting length is $X^{e_{k+1}}$, where $0<e_{k+1}<1/d$.
By \eqref{eq:trivial}, the resulting smoothed twist has magnitude at most
\[
O_\epsilon\bigl(X^{e_{k+1}(1/2+\epsilon)}\bigr)=o\bigl(X^{1/(2d)}\bigr)
\]
for sufficiently small $\epsilon$.
This contradicts part (1) of Lemma~\ref{lem:twists}.

If $e_k=1/d$, let $m=m_k$ be the final integer in Lemma~\ref{lem:phase-composition}.
For every sufficiently large $m$, the resulting phase has leading coefficient $\beta_m=A+Bm>0$, with $B\ne0$.
Following the second-difference argument in \cite[p.~1406]{KP}, we can choose such an $m$ for which $r_m=(\beta_m/C)^d$ is not an integer.
Indeed,
\[
r_{m+2}-2r_{m+1}+r_m
\]
is strictly positive and is $O(m^{d-2})$.
It therefore lies strictly between zero and one for large $m$, which is impossible if $r_m$ is an integer for every sufficiently large integer $m$.
Fix this choice of $m$.
Part (3) of Lemma~\ref{lem:twists}, applied uniformly to the bounded family $W_X$, makes the resulting smoothed twist tend to zero, again contradicting part (1).
\end{proof}

\end{document}